\documentclass[12pt,english,a4paper,oneside]{amsart}

\usepackage[cp1251]{inputenc}
\usepackage[english]{babel}
\usepackage{amsmath,amsthm,amssymb}

\usepackage[
a4paper,
left=22mm,
right=18mm,
top=20mm,
bottom=27mm
]{geometry}

\usepackage{xcolor}
\usepackage[colorlinks]{hyperref}

\newtheorem{theorem}{Theorem}[section]
\newtheorem{lemma}[theorem]{Lemma}
\newtheorem{corollary}[theorem]{Corollary}

\numberwithin{equation}{section}
\theoremstyle{definition}
\newtheorem{definition}[theorem]{Definition}

\title{Equal-weight sampling discretization of $L_p$ norms for $p>2$}

\author{Feng Dai}
\address{F.~Dai, Department of Mathematical and Statistical Sciences, University of Alberta, Edmonton, Alberta T6G 2G1, Canada}
\email{fdai@ualberta.ca}

\author{Egor Kosov}
\address{E.~Kosov, Centre de Recerca Matem\`atica, Campus de Bellaterra, Edifici~C 08193
Bellaterra (Barcelona), Spain.}
\email{kosoved09@gmail.com}

\begin{document}
\begin{abstract}
For $p>2$ and any $N$-dimensional subspace $F_N$ of bounded
measurable functions on a probability space $(\Omega,\mu)$ such that
the natural embedding
$(F_N,\|\cdot\|_{L_2(\mu)})\hookrightarrow L_\infty(\mu)$
has operator norm $O(\sqrt N)$, we show that for every fixed
$\varepsilon\in(0,1)$ there exist $m=O(N^{p/2})$ points
$\xi^1,\ldots,\xi^m\in\Omega$ such that
\[
(1-\varepsilon)\|f\|_{L_p(\mu)}^p
\le\frac1m\sum_{j=1}^m|f(\xi^j)|^p
\le(1+\varepsilon)\|f\|_{L_p(\mu)}^p
\quad\forall f\in F_N.
\]
The order in $N$ is sharp.
\end{abstract}
\maketitle

\section{Introduction}

For a bounded function $f$ on a set $\Omega$,
we use the notation
\[
\|f\|_\infty:= \sup_{x\in \Omega}|f(x)|.
\]

In this paper we prove the following theorem. 

\begin{theorem}\label{thm-sampling-1}
Let $p>2$, $\varepsilon\in(0, 1)$, $N\in\mathbb N$, and $K\ge1$.
Let $F_N$ be a real or complex
$N$-dimensional subspace of bounded measurable functions on a probability space $(\Omega,\mu)$ satisfying
\[
\|f\|_\infty\le\sqrt{KN}\,\|f\|_{L_2(\mu)}
\quad\forall f\in F_N.
\]
Then there exist
$m\le C(p,\varepsilon)(KN)^{p/2}$ points
$\xi_1,\ldots,\xi_m\in\Omega$, with repetitions allowed, such that
\[
(1-\varepsilon)\|f\|_{L_p(\mu)}^p
\le\frac1m\sum_{j=1}^m|f(\xi_j)|^p
\le(1+\varepsilon)\|f\|_{L_p(\mu)}^p
\quad\forall f\in F_N.
\]
\end{theorem}

For independent samples from $\mu$, the corresponding discretization
inequalities hold with any fixed success probability using
$O_{p,\varepsilon}((KN)^{p/2}\log N)$ samples
(see \cite[Corollary~1.3]{DKM} and \cite[Corollary~4.5]{Kosov2021}).

A standard application of Lewis's change of density theorem
\cite{Lewis1978}
yields the following weighted discretization result.

\begin{corollary}\label{cor-weighted-discr}
Let $p>2$, let $(\Omega,\mu)$ be a measure space, and let $F_N$
be an $N$-dimensional real or complex subspace of $L_p(\mu)$.
For every $\varepsilon\in(0,1)$ and every $m\in\mathbb N$
satisfying
\[
m\ge
C(p,\varepsilon)N^{p/2},
\]
there exist points $\xi^1,\ldots,\xi^m\in\Omega$ and weights
$\lambda_1,\ldots,\lambda_m\ge0$ such that
\[
(1-\varepsilon)\|f\|_{L_p(\mu)}^p
\le
\sum_{j=1}^m\lambda_j|f(\xi^j)|^p
\le
(1+\varepsilon)\|f\|_{L_p(\mu)}^p
\quad\forall f\in F_N.
\]
Here point evaluations are understood using fixed measurable
representatives of a basis of $F_N$, extended to $F_N$ by linearity.
\end{corollary}

In particular, this corollary gives the optimal dependence on $N$
for almost-isometric embeddings of $N$-dimensional subspaces
of $L_p[0,1]$ into $\ell_p^m$.
This problem goes back to work of Johnson and Schechtman
\cite{JS82,Schechtman1987} (see \cite{JS} for a detailed discussion).
Given $N$, $p$, and $\varepsilon>0$, one seeks the smallest
dimension $m=m(N,p,\varepsilon)$ such that every such subspace
admits a linear embedding into $\ell_p^m$ with distortion at most
$1+\varepsilon$. Corollary \ref{cor-weighted-discr} implies that one may
take $m=O_{p,\varepsilon}(N^{p/2})$.
For even integers $p$, the optimal order in $N$ was 
established by Schechtman~\cite{Schechtman2011}.
For $p=1$, Reis and Rothvoss~\cite{RR} recently obtained the optimal
order $m=O_{\varepsilon}(N)$.

The proof of Theorem~\ref{thm-sampling-1} is based on the following $p$th moment
analogue of the celebrated two-set partition theorem of Marcus,
Spielman and Srivastava \cite[Corollary~1.5]{MSS}, which resolved the Kadison--Singer problem.

\begin{theorem}\label{thm-division-1}
Let $p>2$, $L\ge2$, and let $m,N\in\mathbb N$ with $m$ even.
Let ${\bf v}_1,\ldots,{\bf v}_m\in\mathbb R^N$ satisfy
$\|{\bf v}_j\|_2\le1$ for $1\le j\le m$.
There exist signs $\eta_1,\ldots,\eta_m\in\{-1,1\}$ with
$\eta_{2j-1}=-\eta_{2j}$ for $1\le j\le m/2$ such that
\[
\biggl|\sum_{j=1}^m\eta_j|\langle{\bf v}_j,x\rangle|^p\biggr|
\le C(p)L^{1-c(p)}
\]
for every $x\in\mathbb R^N$ satisfying
\[
\|x\|_2\le1
\quad\text{and}\quad
\sum_{j=1}^m|\langle{\bf v}_j,x\rangle|^p\le L.
\]
One can take $c(p)=\frac{1}{8+4/r}$,
where $r$ is the smallest integer $r\ge2$ for which $2+2/r<p$.
\end{theorem}

\subsection{Structure of the paper}

In Section \ref{sect-ded} we deduce Theorem~\ref{thm-sampling-1} from
Theorem~\ref{thm-division-1}. 
Sections \ref{sect-weighted} and \ref{sect-key}
are devoted to the proof of Theorem \ref{thm-division-1}.

\subsection{Notation}

For a finite set $J$, $|J|$ denotes its cardinality.
For $V=(V(1),\ldots,V(m))\in\mathbb R^m$, we write
\[
\operatorname{supp}V=\{j\in\{1,\ldots,m\}\colon V(j)\ne0\}.
\]
We use $\log$ for the natural logarithm.

The symbols $c$ and $C$ denote positive absolute constants.
A constant written as $C(p,r)$ depends only on $p$ and $r$, and
similarly for other parameter lists. The values of these constants
may change from one occurrence to the next.

\section{Deduction of Theorem \ref{thm-sampling-1} from Theorem \ref{thm-division-1}}
\label{sect-ded}

\subsection{Proof of Theorem \ref{thm-sampling-1} for real spaces}

Let $m=\lceil A(KN)^{p/2}\rceil$, where $A\ge2$ will be chosen below.
Let $\psi_1,\ldots,\psi_N$ be an orthonormal basis of $F_N$ in
$L_2(\mu)$. For $\omega\in\Omega$, let
\[
{\bf v}(\omega)=(KN)^{-1/2}
\bigl(\psi_1(\omega),\ldots,\psi_N(\omega)\bigr).
\]
The hypothesis of Theorem \ref{thm-sampling-1} gives
\[
\|{\bf v}(\omega)\|_2
=(KN)^{-1/2}
\sup_{\|x\|_2=1}
\biggl|\sum_{k=1}^N x_k\psi_k(\omega)\biggr|
\le1.
\]
By \cite[Corollary~1.3]{DKM}, for $m_0=2^q m$ with $q$ sufficiently
large, there exist points $\xi^1,\ldots,\xi^{m_0}\in\Omega$ such
that, for $J_0=\{1,\ldots,m_0\}$,
\[
\biggl|\frac1{|J_0|}\sum_{j\in J_0}|f(\xi^j)|^p-\|f\|_{L_p(\mu)}^p\biggr|
\le \frac{\varepsilon}{4}\|f\|_{L_p(\mu)}^p
\quad\forall f\in F_N.
\]

Suppose $0\le\ell<q$, $J_\ell\subset J_0$, $|J_\ell|=2^{q-\ell}m$, and
\[
\frac1{|J_\ell|}\sum_{j\in J_\ell}|f(\xi^j)|^p
\le 2\|f\|_{L_p(\mu)}^p
\quad\forall f\in F_N.
\]
If $f=\sum_{k=1}^N x_k\psi_k$ and $\|f\|_{L_p(\mu)}=1$, then
$\|x\|_2=\|f\|_{L_2(\mu)}\le1$ and
\[
\sum_{j\in J_\ell}|\langle{\bf v}(\xi^j),x\rangle|^p
=(KN)^{-p/2}\sum_{j\in J_\ell}|f(\xi^j)|^p
\le \frac{2|J_\ell|}{(KN)^{p/2}}.
\]
By Theorem \ref{thm-division-1} with
$L=\frac{2|J_\ell|}{(KN)^{p/2}}\ge2$, there are signs $\eta_j$ for
$j\in J_\ell$ with exactly half positive. Let
$J_{\ell+1}=\{j\in J_\ell\colon\eta_j=1\}$. 
For $f=\sum_{k=1}^N x_k\psi_k$, we have by homogeneity
\begin{align*}
\biggl|
\frac1{|J_{\ell+1}|}\sum_{j\in J_{\ell+1}}|f(\xi^j)|^p
&-\frac1{|J_\ell|}\sum_{j\in J_\ell}|f(\xi^j)|^p
\biggr|
=\frac1{|J_\ell|}
\biggl|\sum_{j\in J_\ell}\eta_j|f(\xi^j)|^p\biggr|
=
\frac{(KN)^{p/2}}{|J_\ell|}
\biggl|\sum_{j\in J_\ell}\eta_j|\langle{\bf v}(\xi^j),x\rangle|^p\biggr|
\\
&\le C(p)\frac{(KN)^{p/2}}{|J_\ell|}
L^{1-c(p)}\|f\|_{L_p(\mu)}^p
\le C(p)\biggl(\frac{(KN)^{p/2}}{|J_\ell|}\biggr)^{c(p)}
\|f\|_{L_p(\mu)}^p.
\end{align*}

We now choose $A=A(p,\varepsilon)$ such that
\[
C(p)A^{-c(p)}\sum_{d=1}^\infty 2^{-dc(p)}
\le\frac{\varepsilon}{4}.
\]
Since $|J_\ell|=2^{q-\ell}m$, at every step of the construction
we have
\[
\biggl|\frac1{|J_\ell|}\sum_{j\in J_\ell}|f(\xi^j)|^p
-\|f\|_{L_p(\mu)}^p\biggr|
\le
\biggl(\frac{\varepsilon}{4}
+C(p)A^{-c(p)}\sum_{d=1}^\infty 2^{-dc(p)}\biggr)
\|f\|_{L_p(\mu)}^p
\le\frac{\varepsilon}{2}\|f\|_{L_p(\mu)}^p.
\]
This gives the upper bound needed to construct the next set.
The points indexed by $J_q$ give the conclusion since $|J_q|=m$.
\qed

\subsection{The complex case}

Let $\nu$ be the product of $\mu$ and the uniform probability
measure on $[0, 2\pi]$. For $f\in F_N$, let
\[
g_f(\omega,\theta)=\operatorname{Re}(e^{i\theta}f(\omega)).
\]
The functions $g_f$ form a real space of dimension $2N$, and
\[
\|g_f\|_{L_2(\nu)}^2=\frac12\|f\|_{L_2(\mu)}^2,
\quad
\|g_f\|_\infty\le\sqrt{K(2N)}\,\|g_f\|_{L_2(\nu)}.
\]
The real case gives sampling points $(\xi^j,\theta_j)$ for this
space. For each $\alpha\in[0,2\pi]$, apply the discretization
inequalities to $g_{e^{i\alpha}f}$ and integrate in $\alpha$.
Since for every $z\in\mathbb C$,
\[
\int_0^{2\pi}|\operatorname{Re}(e^{i\alpha}z)|^p\,d\alpha
=|z|^p\int_0^{2\pi}|\cos\alpha|^p\,d\alpha,
\]
the same positive factor appears on both sides of the discretization inequalities. Dividing by it
gives the required inequalities for $\xi^1,\ldots,\xi^m\in\Omega$.
\qed

\section{Signs for a weighted family of vectors}
\label{sect-weighted}

\subsection{Existence of appropriate signings via the Lov\'asz local lemma}

We use the following lemma to obtain the signs in
Theorem~\ref{thm-division-1}.

\begin{lemma}\label{lem-paired-signs}
Let $m\in\mathbb N$ be even, let $L\ge2$, and let $\mathcal V$ be
an at most countable set of nonzero vectors in $\mathbb R^m$.
Suppose that $w(V)>0$ for every $V\in\mathcal V$ and
\[
\sum_{\substack{V\in\mathcal V\\V(j)\ne0}}w(V)\le1
\quad\forall j\in\{1,\ldots,m\}.
\]
Then there exist signs $\eta_1,\ldots,\eta_m\in\{-1,1\}$ with
$\eta_{2j-1}=-\eta_{2j}$ for $1\le j\le m/2$ such that
\begin{equation}\label{eq-all-vector-signs}
\biggl|\sum_{j=1}^m\eta_j V(j)\biggr|
\le 2\|V\|_2
\biggl(\log\frac{32L}{w(V)}
+\frac{|\operatorname{supp}V|}{4L}\biggr)^{1/2}
\quad\forall\, V\in\mathcal V.
\end{equation}
\end{lemma}

\begin{proof}

The proof is based on the application of the following
Lov\'asz local lemma \cite[Chapter~5]{LLL}.

\begin{lemma}[Lov\'asz local lemma]
Let $E_1,\ldots,E_n$ be events in a probability space. For each
$j\in\{1,\ldots,n\}$, let $D_j\subset\{1,\ldots,n\}\setminus\{j\}$
be such that $E_j$ is mutually independent of all the events
$\{E_k\colon k\not\in\{j\}\cup D_j\}$.
Assume that there exist $\alpha_1,\ldots,\alpha_n\in[0,1)$ such that
\[
\mathbb P(E_j)\le\alpha_j\prod_{k\in D_j}(1-\alpha_k)
\quad\forall j\in\{1,\ldots,n\}.
\]
Then
\[
\mathbb P\biggl(\bigcap_{j=1}^n E_j^c\biggr)
\ge \prod_{k=1}^n(1-\alpha_k)>0.
\]
\end{lemma}

Let $\sigma_1,\ldots,\sigma_{m/2}$ be independent Rademacher random
variables, taking the values $\pm1$ with probability $1/2$ each.
Let $\eta_{2j-1}=\sigma_j$ and $\eta_{2j}=-\sigma_j$ for
$1\le j\le m/2$. For $V\in\mathcal V$ and $\lambda>0$,
\begin{align*}
\mathbb E\exp\biggl(\lambda\sum_{j=1}^m\eta_jV(j)\biggr)
&=\prod_{j=1}^{m/2}
\cosh\bigl(\lambda\bigl[V(2j-1)-V(2j)\bigr]\bigr)\\
&\le\exp\biggl(\frac{\lambda^2}{2}
\sum_{j=1}^{m/2}\bigl[V(2j-1)-V(2j)\bigr]^2\biggr)
\le\exp(\lambda^2\|V\|_2^2).
\end{align*}
For $s>0$,
Markov's inequality with $\lambda=\frac{s}{2\|V\|_2}$ gives
\[
\mathbb P\biggl(\sum_{j=1}^m\eta_jV(j)>s\|V\|_2\biggr)
\le e^{-s^2/4}.
\]
The signed sum has the same distribution as its negative. Hence,
\begin{equation}\label{eq-one-vector-tail}
\mathbb P\biggl(\biggl|\sum_{j=1}^m\eta_jV(j)\biggr|
>s\|V\|_2\biggr)\le2e^{-s^2/4}.
\end{equation}

Fix a finite subset $\mathcal F\subset\mathcal V$. For $V\in\mathcal F$,
let
\[
E_V:=\Biggl\{
\biggl|\sum_{j=1}^m\eta_jV(j)\biggr|
>
2\|V\|_2\biggl(
\log\frac{32L}{w(V)}+\frac{|\operatorname{supp}V|}{4L}
\biggr)^{1/2}
\Biggr\},
\]
and let
\[
D_V=
\bigcup_{\substack{1\le j\le m/2\\
\{2j-1,2j\}\cap\operatorname{supp}V\ne\varnothing}}
\bigl\{W\in\mathcal F\setminus\{V\}\colon
\{2j-1,2j\}\cap\operatorname{supp}W\ne\varnothing\bigr\}.
\]
The event $E_V$ depends only on the variables $\sigma_j$ for which
$\{2j-1,2j\}\cap\operatorname{supp}V\ne\varnothing$.
For every $W\in\mathcal F\setminus(\{V\}\cup D_V)$, the event $E_W$
depends only on the remaining variables $\sigma_j$. Since the
$\sigma_j$ are independent, $E_V$ is mutually independent of all
the events
\[
\{E_W\colon W\in\mathcal F\setminus(\{V\}\cup D_V)\}.
\]

For $V\in\mathcal F$, let $\alpha_V=\frac{w(V)}{16L}$.
Since $V\ne0$, the assumption on the weights gives $w(V)\le1$.
Hence $0<\alpha_V\le \frac{1}{16L}<1/2$. By the definition of $D_V$,
\begin{align*}
\sum_{W\in D_V}\alpha_W
&\le
\frac1{16L}
\sum_{\substack{1\le j\le m/2\\
\{2j-1,2j\}\cap\operatorname{supp}V\ne\varnothing}}
\sum_{k\in\{2j-1,2j\}}
\sum_{\substack{W\in\mathcal F\\W(k)\ne0}}w(W)\\
&\le
\frac{2}{16L}
\bigl|\{j\in\{1,\ldots,m/2\}\colon
\{2j-1,2j\}\cap\operatorname{supp}V\ne\varnothing\}\bigr|
\le \frac{|\operatorname{supp}V|}{8L},
\end{align*}
where we used the assumption on the weights $w(W)$.

For $0\le t\le 1/2$, $\log(1-t)\ge -2t$,
and therefore, for any $V\in\mathcal F$,
\[
\prod_{W\in D_V}(1-\alpha_W)
\ge \exp\biggl(-2\sum_{W\in D_V}\alpha_W\biggr)
\ge \exp\biggl(-\frac{|\operatorname{supp}V|}{4L}\biggr).
\]
By \eqref{eq-one-vector-tail} and the definition of $E_V$,
\[
\mathbb P(E_V)
\le 2\exp\biggl(
-\log\frac{32L}{w(V)}-\frac{|\operatorname{supp}V|}{4L}
\biggr)
=\alpha_V\exp\biggl(-\frac{|\operatorname{supp}V|}{4L}\biggr)
\le \alpha_V\prod_{W\in D_V}(1-\alpha_W).
\]
The Lov\'asz local lemma gives
\[
\mathbb P\biggl(\bigcap_{V\in\mathcal F}E_V^c\biggr)
\ge \prod_{V\in\mathcal F}(1-\alpha_V)>0.
\]
There are only $2^{m/2}$ choices of signs satisfying
$\eta_{2j-1}=-\eta_{2j}$ for $1\le j\le m/2$. Suppose that none
satisfies \eqref{eq-all-vector-signs} for every $V\in\mathcal V$.
For each choice of signs, there is then a vector $V\in\mathcal V$
for which \eqref{eq-all-vector-signs} fails. These vectors form a
finite subset $\mathcal F\subset\mathcal V$. By the preceding
argument, there is a choice of signs satisfying
\eqref{eq-all-vector-signs} for every $V\in\mathcal F$, which is a contradiction.
\end{proof}

To apply Lemma~\ref{lem-paired-signs} in the proof of
Theorem~\ref{thm-division-1}, we construct
an appropriate family of vectors and weights.
For $b>0$, let
\[
\phi_{b,p}(s)=\min\{|s|^p,(2b)^p\}-\min\{|s|^p,b^p\},\quad s\in \mathbb{R}.
\]
Also, throughout the paper we will use the convention
\[
b_k:=2^{-k},\quad k\in \mathbb{N}. 
\]

\begin{lemma}\label{lemma-decomp-1}
Let $p>2$, $L\ge2$, and $u\in(0, 1]$. Let
$m,N,r\in\mathbb{N}$ with $r\ge2$, and let
${\bf v}_1,\ldots,{\bf v}_m\in\mathbb{R}^N$ satisfy
$\|{\bf v}_j\|_2\le1$ for $j\in\{1, \ldots, m\}$. 
There exist an at most countable set
$\mathcal V\subset\mathbb{R}^m\setminus\{0\}$ and weights
$w(V)\in(0,1]$ for $V\in\mathcal V$ such that
\begin{equation}\label{eq:decomp-row}
\sum_{\substack{V\in\mathcal V\\ V(j)\ne0}}w(V)\le1\quad \forall j\in\{1, \ldots, m\}
\end{equation}
and the following property holds.
For every $k\in\mathbb{N}$ and every
$x\in\mathbb{R}^N$ satisfying
\[
\|x\|_2\le1
\quad\text{and}\quad
\sum_{j=1}^m|\langle{\bf v}_j,x\rangle|^p\le L,
\]
there exist $s_k\in\mathbb{R}^m$ and a finite subset
$\mathcal V(x,k)\subset\mathcal V$ whose vectors have pairwise
disjoint supports, such that
\[
|\mathcal V(x,k)|\le C(r)(ub_k)^{-2},\quad
\sum_{V\in\mathcal V(x,k)}\log\frac1{w(V)}
\le C(p,r)(ub_k)^{-2-2/r}\log\frac{2L}{ub_k},
\]
\[
\max_{1\le j\le m}
|s_k(j)-\langle{\bf v}_j,x\rangle|\le\frac{ub_k}{4}
\]
and
\[
b_k^{-p}\phi_{b_k,p}(s_k(j))=\sum_{V\in\mathcal V(x,k)}V(j)\quad \forall j\in\{1, \ldots, m\}.
\]
\end{lemma}

We now use Lemma \ref{lemma-decomp-1}
to deduce Theorem \ref{thm-division-1}.

\subsection{Deduction of Theorem \ref{thm-division-1} from Lemma \ref{lemma-decomp-1}}

Let $r$ be the smallest integer $r\ge2$ for which $2+2/r<p$,
and let $u\in(0,1]$ be chosen below. Lemma~\ref{lemma-decomp-1}
gives a family $\mathcal V$ and weights $w(V)$ satisfying
\eqref{eq:decomp-row}. By Lemma~\ref{lem-paired-signs}, there are
signs $\eta_1,\ldots,\eta_m\in\{-1,1\}$ satisfying
$\eta_{2j-1}=-\eta_{2j}$ for $1\le j\le m/2$ and
\eqref{eq-all-vector-signs} for every $V\in\mathcal V$.

Fix $x\in\mathbb R^N$ satisfying
\[
\|x\|_2\le1
\quad\text{and}\quad
\sum_{j=1}^m|\langle{\bf v}_j,x\rangle|^p\le L.
\]
For each $k\in\mathbb N$, let $s_k$ and $\mathcal V(x,k)$ be given by
Lemma~\ref{lemma-decomp-1}.

Since $|\langle{\bf v}_j,x\rangle|\le1$, we have
\[
|\langle{\bf v}_j,x\rangle|^p=
\sum_{k=1}^\infty\phi_{b_k,p}(\langle{\bf v}_j,x\rangle).
\]

If $|\langle{\bf v}_j,x\rangle|\le3b_k/4$, then
\[
|s_k(j)|\le|\langle{\bf v}_j,x\rangle|+\frac{ub_k}{4}\le b_k,
\]
and
$\phi_{b_k,p}(\langle{\bf v}_j,x\rangle) = 
\phi_{b_k,p}(s_k(j)) = 0$. For the remaining
coordinates, we have
\[
\sum_{k=1}^\infty b_k^p|\{j\colon |\langle{\bf v}_j,x\rangle|>3b_k/4\}|
=\sum_{j=1}^m\sum_{b_k<\frac43|\langle{\bf v}_j,x\rangle|}b_k^p
\le\frac{(4/3)^p}{1-2^{-p}}
\sum_{j=1}^m|\langle{\bf v}_j,x\rangle|^p
\le C(p)L.
\]

Since
\[
\phi_{b_k,p}(s)
=\max\{0,\min\{|s|,2b_k\}^p-b_k^p\},
\]
the mean value theorem gives
\[
|\phi_{b_k,p}(s)-\phi_{b_k,p}(t)|
\le p(2b_k)^{p-1}
\bigl|\min\{|s|,2b_k\}-\min\{|t|,2b_k\}\bigr|
\le p(2b_k)^{p-1}|s-t|
\]
for $s,t\in\mathbb R$. 
Therefore, since $|s_k(j)-\langle{\bf v}_j,x\rangle|\le ub_k/4$, we obtain
\[
\sum_{k=1}^\infty\sum_{j=1}^m
|\phi_{b_k,p}(s_k(j))-\phi_{b_k,p}(\langle{\bf v}_j,x\rangle)|
\le C(p)u\sum_{k=1}^\infty b_k^p
|\{j\colon |\langle{\bf v}_j,x\rangle|>3b_k/4\}|
\le C(p)uL.
\]

For $V\in\mathcal V(x,k)$ and $j\in\operatorname{supp}V$, the
disjointness of the supports gives
\[
0<V(j)=b_k^{-p}\phi_{b_k,p}(s_k(j))\le 2^p-1.
\]
Thus, $\operatorname{supp}V\subset \{j\colon |\langle{\bf v}_j,x\rangle|>3b_k/4\}$,
since otherwise $|s_k(j)|\le b_k$ and $\phi_{b_k,p}(s_k(j)) =0$. Since the supports
are disjoint for each $k$,
\[
\sum_{k=1}^\infty b_k^p
\sum_{V\in\mathcal V(x,k)}|\operatorname{supp}V|
\le
\sum_{k=1}^\infty b_k^p
|\{j\colon |\langle{\bf v}_j,x\rangle|>3b_k/4\}|
\le C(p)L.
\]
Also, $\|V\|_2^2\le(2^p-1)^2|\operatorname{supp}V|$, so
\[
\sum_{k=1}^\infty b_k^p
\sum_{V\in\mathcal V(x,k)}\|V\|_2^2\le C(p)L.
\]

By the bounds on $|\mathcal V(x,k)|$ and
$\sum_{V\in\mathcal V(x,k)}\log(1/w(V))$ in
Lemma~\ref{lemma-decomp-1}, we have
\begin{align*}
&\sum_{k=1}^\infty b_k^p\sum_{V\in\mathcal V(x,k)}
\biggl(\log\frac{32L}{w(V)}+\frac{|\operatorname{supp}V|}{4L}\biggr)\\
&\le C(r)u^{-2}\log(32L)\sum_{k=1}^\infty b_k^{p-2}
+C(p,r)u^{-2-2/r}
\sum_{k=1}^\infty b_k^{p-2-2/r}\log\frac{2L}{ub_k}
+C(p)
\\
&\le C(p)u^{-2-2/r}\log\frac{2L}{u}.
\end{align*}
We point out that here we used the assumption $p>2+2/r$.

By Lemma~\ref{lemma-decomp-1},
\[
\sum_{j=1}^m\eta_j\phi_{b_k,p}(s_k(j))
=b_k^p\sum_{V\in\mathcal V(x,k)}\sum_{j=1}^m\eta_jV(j).
\]
Using \eqref{eq-all-vector-signs} and Cauchy--Schwarz, we obtain
\begin{align*}
&\sum_{k=1}^\infty\biggl|\sum_{j=1}^m\eta_j\phi_{b_k,p}(s_k(j))\biggr|
\le \sum_{k=1}^\infty b_k^p
\sum_{V\in\mathcal V(x,k)}\biggl|\sum_{j=1}^m\eta_jV(j)\biggr|\\
&\le 2\biggl(\sum_{k=1}^\infty b_k^p
\sum_{V\in\mathcal V(x,k)}\|V\|_2^2\biggr)^{1/2}
\biggl(\sum_{k=1}^\infty b_k^p\sum_{V\in\mathcal V(x,k)}
\biggl(\log\frac{32L}{w(V)}
+\frac{|\operatorname{supp}V|}{4L}\biggr)\biggr)^{1/2}\\
&\le C(p)L^{1/2}u^{-1-1/r}
\biggl(\log\frac{2L}{u}\biggr)^{1/2}.
\end{align*}
Consequently,
\begin{align*}
\biggl|\sum_{j=1}^m\eta_j|\langle{\bf v}_j,x\rangle|^p\biggr|
&\le \sum_{k=1}^\infty
\biggl|\sum_{j=1}^m\eta_j\phi_{b_k,p}(s_k(j))\biggr|
+\sum_{k=1}^\infty\sum_{j=1}^m
|\phi_{b_k,p}(s_k(j))-\phi_{b_k,p}(\langle{\bf v}_j,x\rangle)|\\
&\le C(p)\biggl(
uL+L^{1/2}u^{-1-1/r}\biggl(\log\frac{2L}{u}\biggr)^{1/2}
\biggr).
\end{align*}

With $u=L^{-c(p)}$, we have $uL=L^{1-c(p)}$ and
$\log(2L/u)\le (1+c(p))\log(2L)\le CL^{1/2}$. Since
$c(p)(2+1/r)=1/4$, we have
\[
L^{1/2}u^{-1-1/r}\biggl(\log\frac{2L}{u}\biggr)^{1/2}
\le CL^{3/4+c(p)(1+1/r)}
=CL^{1-c(p)},
\]
which completes the proof.
\qed

\section{Proof of Lemma \ref{lemma-decomp-1}}
\label{sect-key}

\subsection{Construction of the approximating matrices}

\begin{definition}
For an $m\times m$ matrix $M$, let $s(M)$ be the largest number
of nonzero entries in any row or column of $M$.
\end{definition}

The key part of the proof of 
Lemma \ref{lemma-decomp-1} is the following construction.

\begin{lemma}\label{lemma-key}
Let $p>2$, $L\ge2$, $h\in(0,1/8)$, and let
$m,N,r\in\mathbb{N}$ with $r\ge2$. Let vectors
${\bf v}_1,\ldots,{\bf v}_m\in\mathbb{R}^N$ satisfy
$\|{\bf v}_j\|_2\le 1$ for $1\le j\le m$.
There exist real $m\times m$ matrices $M_1,\ldots,M_r$ such that,
for every $x\in\mathbb{R}^N$ with
\begin{equation}\label{eq-x-cond}
\|x\|_2\le 1
\quad\text{and}\quad
\sum_{j=1}^m|\langle {\bf v}_j,x\rangle|^p\le L,
\end{equation}
there exist integer vectors $z_1,\ldots,z_r\in\mathbb{Z}^m$ satisfying
\[
\max_{1\le j\le m}
\biggl|\langle {\bf v}_j,x\rangle-\sum_{\ell=1}^r(M_\ell z_\ell)_j\biggr|
\le (r+3)h,
\]
\[
\sum_{\ell=1}^r\|z_\ell\|_1\le h^{-2},
\quad\text{and}\quad
\sum_{\ell=1}^r\|z_\ell\|_1\log(2+s(M_\ell))
\le C(p,r)h^{-2-2/r}\log(2L/h).
\]
\end{lemma}

\begin{proof}
{\bf Step 1: preliminary minimization construction.}
Let $Q$ be a positive integer to be chosen below. For
$a\in\{0,\ldots,2Q-1\}$, let $q_a$ satisfy
\[
\frac1{q_a}=\frac1p-\frac{a}{4pQ}.
\]
In particular, $p\le q_a<2p$. Let $\lambda=h^p/L$.

For $j\in\{1,\ldots,m\}$ and for a bijection
$\pi\colon\{1,\ldots,m\}\to\{1,\ldots,m\}$, let
\[
J_{ja}^\pi({\bf u})=\frac12\|{\bf u}-{\bf v}_j\|_2^2
+\frac{\lambda}{q_a}
\sum_{k\colon \pi(k)\ge\pi(j)}|\langle{\bf v}_k,{\bf u}\rangle|^{q_a},
\quad\text{and}\quad
m_j^\pi(a):=\min_{{\bf u}\in\mathbb R^N}J_{ja}^\pi({\bf u}).
\]
The function $J_{ja}^\pi$ is continuous and tends to infinity as
$\|{\bf u}\|_2\to\infty$, so it attains its global minimum. The quadratic term is strictly convex, and each
summand in the second term is convex since $q_a>1$. Thus
$J_{ja}^\pi$ has a unique minimizer ${\bf u}_{ja}^\pi$. Evaluating
$J_{ja}^\pi$ at ${\bf u}=0$ gives
\begin{equation}\label{eq:matrix-min-est}
0\le m_j^\pi(a)\le J_{ja}^\pi(0)
=\frac12\|{\bf v}_j\|_2^2\le\frac12.
\end{equation}
Since $\nabla J_{ja}^\pi({\bf u}_{ja}^\pi)=0$, we have
\begin{equation}\label{eq:matrix-minimizer}
{\bf v}_j-{\bf u}_{ja}^\pi
=\lambda\sum_{k\colon \pi(k)\ge\pi(j)}
|\langle{\bf v}_k,{\bf u}_{ja}^\pi\rangle|^{q_a-2}
\langle{\bf v}_k,{\bf u}_{ja}^\pi\rangle\,{\bf v}_k.
\end{equation}
Taking the inner product with ${\bf u}_{ja}^\pi$ gives
\[
\|{\bf u}_{ja}^\pi\|_2^2
+\lambda\sum_{k\colon \pi(k)\ge\pi(j)}
|\langle{\bf v}_k,{\bf u}_{ja}^\pi\rangle|^{q_a}
=\langle{\bf v}_j,{\bf u}_{ja}^\pi\rangle
\le \|{\bf u}_{ja}^\pi\|_2.
\]
In particular, $\|{\bf u}_{ja}^\pi\|_2^2\le\|{\bf u}_{ja}^\pi\|_2$,
so $\|{\bf u}_{ja}^\pi\|_2\le1$. The preceding inequality also gives
\begin{equation}\label{eq:matrix-penalty}
\lambda\sum_{k\colon \pi(k)\ge\pi(j)}
|\langle{\bf v}_k,{\bf u}_{ja}^\pi\rangle|^{q_a}\le1.
\end{equation}

For every $x$ satisfying \eqref{eq-x-cond}, the equality
\eqref{eq:matrix-minimizer} and H\"older's inequality with exponents
$\frac{p}{p-1}$ and $p$ give
\[
|\langle{\bf v}_j-{\bf u}_{ja}^\pi,x\rangle|
\le \lambda
\biggl(\sum_{k\colon \pi(k)\ge\pi(j)}
|\langle{\bf v}_k,{\bf u}_{ja}^\pi\rangle|^{\frac{(q_a-1)p}{p-1}}
\biggr)^{1-1/p}L^{1/p}.
\]
Since $q_a\ge p$, we have $\frac{(q_a-1)p}{p-1}\ge q_a$. Also
$|\langle{\bf v}_k,{\bf u}_{ja}^\pi\rangle|\le1$, because both
vectors have norm at most one. Thus, by \eqref{eq:matrix-penalty},
\[
\biggl(\sum_{k\colon \pi(k)\ge\pi(j)}
|\langle{\bf v}_k,{\bf u}_{ja}^\pi\rangle|^{\frac{(q_a-1)p}{p-1}}
\biggr)^{1-1/p}
\le
\biggl(\sum_{k\colon \pi(k)\ge\pi(j)}
|\langle{\bf v}_k,{\bf u}_{ja}^\pi\rangle|^{q_a}
\biggr)^{1-1/p}
\le \lambda^{-1+1/p}.
\]
Consequently,
\begin{equation}\label{eq:matrix-measurement}
|\langle{\bf v}_j-{\bf u}_{ja}^\pi,x\rangle|
\le(\lambda L)^{1/p}=h.
\end{equation}

\medskip
\noindent{\bf Step 2: the choice of $\pi$.}
Let $\pi$ be a bijection that minimizes
\[
\sum_{j=1}^m\sum_{a=0}^{2Q-1}m_j^\pi(a)
\]
over all bijections of $\{1,\ldots,m\}$. For $j,k\in\{1,\ldots,m\}$,
let
\[
E_{jk}=
\begin{cases}
\displaystyle\sum_{a=0}^{2Q-1}\frac{\lambda}{q_a}
|\langle{\bf v}_k,{\bf u}_{ja}^\pi\rangle|^{q_a},
& \pi(k)\ge\pi(j),\\
0, & \pi(k)<\pi(j).
\end{cases}
\]
For every $j\in\{1,\ldots,m\}$, by \eqref{eq:matrix-min-est},
\begin{equation}\label{eq:matrix-row}
\sum_{k=1}^m E_{jk}
=\sum_{a=0}^{2Q-1}\frac{\lambda}{q_a}
\sum_{k\colon \pi(k)\ge\pi(j)}
|\langle{\bf v}_k,{\bf u}_{ja}^\pi\rangle|^{q_a}
\le\sum_{a=0}^{2Q-1}J_{ja}^\pi({\bf u}_{ja}^\pi)
=\sum_{a=0}^{2Q-1}m_j^\pi(a)\le Q.
\end{equation}

For $k\in\{1,\ldots,m\}$, let $\pi'$ be the bijection given by
\[
\pi'(j)=
\begin{cases}
1, & j=k,\\
\pi(j)+1, & \pi(j)<\pi(k),\\
\pi(j), & \pi(j)>\pi(k).
\end{cases}
\]
If $\pi(j)<\pi(k)$, then $\pi'(k)=1<\pi'(j)$ and
\[
\{\nu\colon \pi'(\nu)\ge\pi'(j)\}
=\{\nu\colon \pi(\nu)\ge\pi(j)\}\setminus\{k\}.
\]
Thus,
\[
J_{ja}^{\pi'}({\bf u}_{ja}^\pi)
=J_{ja}^\pi({\bf u}_{ja}^\pi)
-\frac{\lambda}{q_a}|\langle{\bf v}_k,{\bf u}_{ja}^\pi\rangle|^{q_a}
=m_j^\pi(a)
-\frac{\lambda}{q_a}|\langle{\bf v}_k,{\bf u}_{ja}^\pi\rangle|^{q_a}.
\]
Taking the minimum of $J_{ja}^{\pi'}$ gives
\[
m_j^{\pi'}(a)
\le J_{ja}^{\pi'}({\bf u}_{ja}^\pi)
=m_j^\pi(a)
-\frac{\lambda}{q_a}|\langle{\bf v}_k,{\bf u}_{ja}^\pi\rangle|^{q_a}.
\]
If $\pi(j)>\pi(k)$, then $J_{ja}^{\pi'}=J_{ja}^\pi$ and
$m_j^{\pi'}(a)=m_j^\pi(a)$. For $j=k$, \eqref{eq:matrix-min-est}
gives $\sum_{a=0}^{2Q-1}m_k^{\pi'}(a)\le Q$. By the choice of $\pi$,
\[
0\le
\sum_{j=1}^m\sum_{a=0}^{2Q-1}(m_j^{\pi'}(a)-m_j^\pi(a))
\le Q-\sum_{a=0}^{2Q-1}m_k^\pi(a)
-\sum_{j\colon \pi(j)<\pi(k)}E_{jk}.
\]
Since
\[
E_{kk}\le\sum_{a=0}^{2Q-1}J_{ka}^\pi({\bf u}_{ka}^\pi)
=\sum_{a=0}^{2Q-1}m_k^\pi(a)
\]
and $E_{jk}=0$ when $\pi(j)>\pi(k)$, we obtain
\begin{equation}\label{eq:matrix-column}
\sum_{j=1}^m E_{jk}
=E_{kk}+\sum_{j\colon \pi(j)<\pi(k)}E_{jk}
\le Q.
\end{equation}

\medskip
\noindent{\bf Step 3: auxiliary sets of indexes.}
For $\tau>0$, let
\begin{equation}\label{eq:matrix-keep}
A_\tau:=\biggl\{(j,k)\colon \pi(k)\ge\pi(j)
\quad\text{and}\quad
\max\Bigl\{E_{jk},\max_{1\le\nu\le m}
\min\{E_{j\nu},E_{k\nu}\}\Bigr\}>\tau\biggr\}.
\end{equation}
From \eqref{eq:matrix-row} and \eqref{eq:matrix-column} we conclude that
\[
|\{k\colon E_{jk}>\tau\}|\le\frac{Q}{\tau}
\quad\text{and}\quad
|\{j\colon E_{jk}>\tau\}|\le\frac{Q}{\tau}.
\]
For each $j\in\{1,\ldots,m\}$,
\begin{equation}\label{eq:matrix-row-count}
|\{k\colon (j,k)\in A_\tau\}|
\le
|\{k\colon E_{jk}>\tau\}|
+\sum_{\nu\colon E_{j\nu}>\tau}|\{k\colon E_{k\nu}>\tau\}|
\le\frac{Q}{\tau}+\biggl(\frac{Q}{\tau}\biggr)^2.
\end{equation}
For each $k\in\{1,\ldots,m\}$,
\begin{equation}\label{eq:matrix-column-count}
|\{j\colon (j,k)\in A_\tau\}|
\le
|\{j\colon E_{jk}>\tau\}|
+\sum_{\nu\colon E_{k\nu}>\tau}|\{j\colon E_{j\nu}>\tau\}|
\le\frac{Q}{\tau}+\biggl(\frac{Q}{\tau}\biggr)^2.
\end{equation}

Suppose $\tau\in(0,\frac{\lambda}{2p}]$, $\pi(k)\ge\pi(j)$, and
$(j,k)\notin A_\tau$. Then
\[
E_{jk}\le\tau
\quad\text{and}\quad
\min\{E_{j\nu},E_{k\nu}\}\le\tau
\quad\forall \nu\in\{1,\ldots,m\}.
\]
For $a,a'\in\{0,\ldots,2Q-1\}$ with $a>a'$ and for $\nu$ with
$\pi(\nu)\ge\pi(k)$, we have
\[
|\langle{\bf v}_\nu,{\bf u}_{ja'}^\pi\rangle|^{q_{a'}}
\le\frac{q_{a'}}{\lambda}E_{j\nu}
\le\frac{2p}{\lambda}E_{j\nu}
\quad\text{and}\quad
|\langle{\bf v}_\nu,{\bf u}_{ka}^\pi\rangle|^{q_a}
\le\frac{q_a}{\lambda}E_{k\nu}
\le\frac{2p}{\lambda}E_{k\nu}.
\]
For $s,t\ge0$ and $1>\alpha>\beta>0$,
\[
s^\alpha t^{1-\beta}
\le(\min\{s,t\})^{\alpha-\beta}\max\{s,t\}
\le(\min\{s,t\})^{\alpha-\beta}(s+t).
\]
Applying this estimate with $\alpha=1/q_{a'}$ and $\beta=1/q_a$,
when $\pi(\nu)\ge\pi(k)$, we obtain
\[
|\langle{\bf v}_\nu,{\bf u}_{ja'}^\pi\rangle|
\,|\langle{\bf v}_\nu,{\bf u}_{ka}^\pi\rangle|^{q_a-1}
\le
\biggl(\frac{2p\tau}{\lambda}\biggr)^{1/q_{a'}-1/q_a}
\biggl(
|\langle{\bf v}_\nu,{\bf u}_{ja'}^\pi\rangle|^{q_{a'}}
+
|\langle{\bf v}_\nu,{\bf u}_{ka}^\pi\rangle|^{q_a}
\biggr).
\]
By \eqref{eq:matrix-penalty},
\begin{align*}
&\lambda\sum_{\nu\colon \pi(\nu)\ge\pi(k)}
|\langle{\bf v}_\nu,{\bf u}_{ja'}^\pi\rangle|
\,|\langle{\bf v}_\nu,{\bf u}_{ka}^\pi\rangle|^{q_a-1}\\
&\le
\biggl(\frac{2p\tau}{\lambda}\biggr)^{1/q_{a'}-1/q_a}
\biggl(
\lambda\sum_{\nu\colon \pi(\nu)\ge\pi(j)}
|\langle{\bf v}_\nu,{\bf u}_{ja'}^\pi\rangle|^{q_{a'}}
+\lambda\sum_{\nu\colon \pi(\nu)\ge\pi(k)}
|\langle{\bf v}_\nu,{\bf u}_{ka}^\pi\rangle|^{q_a}
\biggr)
\le2\biggl(\frac{2p\tau}{\lambda}\biggr)^{1/q_{a'}-1/q_a}.
\end{align*}
By \eqref{eq:matrix-minimizer},
\[
|\langle{\bf u}_{ka}^\pi,{\bf u}_{ja'}^\pi\rangle|
\le
|\langle{\bf v}_k,{\bf u}_{ja'}^\pi\rangle|
+\lambda\sum_{\nu\colon \pi(\nu)\ge\pi(k)}
|\langle{\bf v}_\nu,{\bf u}_{ja'}^\pi\rangle|
|\langle{\bf v}_\nu,{\bf u}_{ka}^\pi\rangle|^{q_a-1}.
\]
Since $E_{jk}\le\tau$ and $q_{a'}<2p$,
\[
|\langle{\bf v}_k,{\bf u}_{ja'}^\pi\rangle|
\le\biggl(\frac{q_{a'}}{\lambda}E_{jk}\biggr)^{1/q_{a'}}
\le\biggl(\frac{2p\tau}{\lambda}\biggr)^{1/q_{a'}}.
\]
Thus,
\[
|\langle{\bf u}_{ka}^\pi,{\bf u}_{ja'}^\pi\rangle|
\le\biggl(\frac{2p\tau}{\lambda}\biggr)^{1/q_{a'}}
+2\biggl(\frac{2p\tau}{\lambda}\biggr)^{\frac{a-a'}{4pQ}}
\le3\biggl(\frac{2p\tau}{\lambda}\biggr)^{\frac{a-a'}{4pQ}},
\]
since $\frac{2p\tau}{\lambda}\le1$ and
$\frac1{q_{a'}}-\frac1{q_a}=\frac{a-a'}{4pQ}<\frac1{q_{a'}}$.

For $d\in\{1,\ldots,Q\}$, let
\begin{equation}\label{eq:matrix-threshold}
\tau_d=\frac{\lambda}{2p}
\biggl(\frac{h^2}{12}\biggr)^{\frac{4pQ}{d}}.
\end{equation}
Then $\tau_d\in(0,\frac{\lambda}{2p}]$. If $\pi(k)\ge\pi(j)$,
$(j,k)\notin A_{\tau_d}$, and $a,a'\in\{0,\ldots,2Q-1\}$ satisfy
$a-a'\ge d$, the preceding estimate gives
\begin{equation}\label{eq:matrix-small-inner-product}
|\langle{\bf u}_{ka}^\pi,{\bf u}_{ja'}^\pi\rangle|
\le3\biggl(\frac{2p\tau_d}{\lambda}\biggr)^{\frac{a-a'}{4pQ}}
=3\biggl(\frac{h^2}{12}\biggr)^{\frac{a-a'}{d}}
\le\frac{h^2}{4}.
\end{equation}

\medskip
\noindent{\bf Step 4: construction of the matrices $M_\ell$.}
If $0\le a<a'\le2Q-1$, then $q_a<q_{a'}$. Since
$|\langle{\bf v}_k,{\bf u}_{ja}^\pi\rangle|\le1$, we have
\[
\frac{|\langle{\bf v}_k,{\bf u}_{ja}^\pi\rangle|^{q_{a'}}}{q_{a'}}
\le
\frac{|\langle{\bf v}_k,{\bf u}_{ja}^\pi\rangle|^{q_a}}{q_a}.
\]
Thus,
\[
J_{ja'}^\pi({\bf u}_{ja}^\pi)
\le J_{ja}^\pi({\bf u}_{ja}^\pi)=m_j^\pi(a).
\]
The function
\[
F({\bf u}):=J_{ja'}^\pi({\bf u})
-\frac12\|{\bf u}-{\bf u}_{ja'}^\pi\|_2^2
\]
is convex because the difference of the two quadratic terms is affine.
Its gradient vanishes at ${\bf u}_{ja'}^\pi$, where its value is
$m_j^\pi(a')$. Therefore,
\begin{align*}
m_j^\pi(a)-m_j^\pi(a')
&\ge J_{ja'}^\pi({\bf u}_{ja}^\pi)-m_j^\pi(a')
=F({\bf u}_{ja}^\pi)-F({\bf u}_{ja'}^\pi)
+\frac12\|{\bf u}_{ja}^\pi-{\bf u}_{ja'}^\pi\|_2^2\\
&\ge \langle\nabla F({\bf u}_{ja'}^\pi),
{\bf u}_{ja}^\pi-{\bf u}_{ja'}^\pi\rangle
+\frac12\|{\bf u}_{ja}^\pi-{\bf u}_{ja'}^\pi\|_2^2
=\frac12\|{\bf u}_{ja}^\pi-{\bf u}_{ja'}^\pi\|_2^2.
\end{align*}
For integers $d',d$ with $0\le d'<d\le Q$, applying the preceding
inequality to the indices $a-d$ and $a-d'$ gives
\begin{align}\label{eq:matrix-difference}
\frac1Q\sum_{a=Q}^{2Q-1}
\|{\bf u}_{j,a-d'}^\pi-{\bf u}_{j,a-d}^\pi\|_2^2
&\le\frac2Q\sum_{a=Q}^{2Q-1}
\bigl(m_j^\pi(a-d)-m_j^\pi(a-d')\bigr)\\
&=\frac2Q\biggl(
\sum_{a=Q-d}^{Q-d'-1}m_j^\pi(a)
-\sum_{a=2Q-d}^{2Q-d'-1}m_j^\pi(a)
\biggr)
\le\frac{d-d'}{Q},
\nonumber
\end{align}
where the last inequality follows from \eqref{eq:matrix-min-est}.

Let
\[
Q=\bigl\lceil h^{-2/r}\bigr\rceil^r
\quad\text{and}\quad
d_\ell=\bigl\lceil h^{-2/r}\bigr\rceil^{r-\ell},
\quad \ell\in\{0,\ldots,r\}.
\]
Then $h^{-2}\le Q\le2^rh^{-2}$, $Q=d_0>d_1>\ldots>d_r=1$,
and $\frac{d_{\ell-1}}{d_\ell}=\lceil h^{-2/r}\rceil$ for $1\le\ell\le r$.

In $(\mathbb R^N)^Q$, with coordinates indexed by
$a=Q,\ldots,2Q-1$, we use the inner product
\[
\langle{\bf Y},{\bf W}\rangle_Q
=\frac1Q\sum_{a=Q}^{2Q-1}\langle{\bf Y}_a,{\bf W}_a\rangle
\]
and the norm $\|{\bf Y}\|_Q=\langle{\bf Y},{\bf Y}\rangle_Q^{1/2}$.
For $1\le j\le m$, let
\[
{\bf W}_j=({\bf u}_{ja}^\pi)_{a=Q}^{2Q-1}
\quad\text{and}\quad
{\bf U}_{j1}=({\bf u}_{j,a-d_1}^\pi)_{a=Q}^{2Q-1}.
\]
For $2\le\ell\le r$, let
\[
{\bf U}_{j\ell}
=({\bf u}_{j,a-d_\ell}^\pi-{\bf u}_{j,a-d_{\ell-1}}^\pi)_{a=Q}^{2Q-1}.
\]
Since $\|{\bf u}_{ja}^\pi\|_2\le1$, we have
$\|{\bf U}_{j1}\|_Q^2\le1=\frac{d_0}{Q}$. For $2\le\ell\le r$,
\eqref{eq:matrix-difference} gives
\begin{equation}\label{eq:matrix-U-norm}
\|{\bf U}_{j\ell}\|_Q^2
\le\frac{d_{\ell-1}-d_\ell}{Q}
\le\frac{d_{\ell-1}}{Q}.
\end{equation}
For $a=Q,\ldots,2Q-1$,
\[
\biggl(\sum_{\ell=1}^r{\bf U}_{j\ell}\biggr)_a
={\bf u}_{j,a-d_1}^\pi
+\sum_{\ell=2}^r
\bigl({\bf u}_{j,a-d_\ell}^\pi-{\bf u}_{j,a-d_{\ell-1}}^\pi\bigr)
={\bf u}_{j,a-d_r}^\pi
={\bf u}_{j,a-1}^\pi.
\]
Thus, by \eqref{eq:matrix-difference} with $d'=0$ and $d=1$,
\begin{equation}\label{eq-W-est}
\biggl\|{\bf W}_j-\sum_{\ell=1}^r{\bf U}_{j\ell}\biggr\|_Q^2
=\frac1Q\sum_{a=Q}^{2Q-1}\|{\bf u}_{ja}^\pi-{\bf u}_{j,a-1}^\pi\|_2^2
\le\frac1Q\le h^2.
\end{equation}

For $1\le\ell\le r$, let $M_\ell$ be the $m\times m$ matrix with entries
\[
(M_\ell)_{kj}=
\begin{cases}
\displaystyle\frac{hQ}{d_{\ell-1}}
\langle{\bf W}_k,{\bf U}_{j\ell}\rangle_Q,
& (j,k)\in A_{\tau_{d_\ell}},\\
0, & (j,k)\notin A_{\tau_{d_\ell}}.
\end{cases}
\]
Suppose $\pi(k)\ge\pi(j)$ and $(j,k)\notin A_{\tau_{d_\ell}}$.
For $Q\le a\le2Q-1$, \eqref{eq:matrix-small-inner-product}
with $d=d_\ell$ gives
\[
|\langle{\bf u}_{ka}^\pi,{\bf u}_{ja'}^\pi\rangle|
\le\frac{h^2}{4}
\quad\text{for}\quad
a'\in\{a-d_\ell,a-d_{\ell-1}\},
\]
since $d_{\ell-1}\ge d_\ell$. By the definition of ${\bf U}_{j\ell}$,
\[
|\langle{\bf u}_{ka}^\pi,({\bf U}_{j\ell})_a\rangle|
\le
\begin{cases}
\frac{h^2}{4}, & \ell=1,\\
\frac{h^2}{4}+\frac{h^2}{4}, & 2\le\ell\le r.
\end{cases}
\]
Therefore,
\begin{equation}\label{eq:matrix-inner-prod-est}
|\langle{\bf W}_k,{\bf U}_{j\ell}\rangle_Q|
\le\frac1Q\sum_{a=Q}^{2Q-1}
|\langle{\bf u}_{ka}^\pi,({\bf U}_{j\ell})_a\rangle|
\le\frac{h^2}{2}.
\end{equation}

If $(M_\ell)_{kj}\ne0$, then $(j,k)\in A_{\tau_{d_\ell}}$. By
\eqref{eq:matrix-row-count} and \eqref{eq:matrix-column-count},
\[
s(M_\ell)\le\frac{Q}{\tau_{d_\ell}}
+\biggl(\frac{Q}{\tau_{d_\ell}}\biggr)^2.
\]
Since $\tau_{d_\ell}\le\frac{\lambda}{2p}<1\le Q$, we have
$\frac{Q}{\tau_{d_\ell}}\ge1$. By \eqref{eq:matrix-threshold}
and $\lambda=h^p/L$,
\begin{align}\label{eq:matrix-sparsity}
\log(2+s(M_\ell))
&\le\log 4+2\log\biggl(\frac{Q}{\tau_{d_\ell}}\biggr)\\
&=\log 4+2\log(2pQLh^{-p})+\frac{8pQ}{d_\ell}\log(12/h^2)
\le C(p,r)\frac{Q}{d_\ell}\log(2L/h).
\nonumber
\end{align}
For the last inequality, we used $Q\le2^rh^{-2}$,
$\frac{Q}{d_\ell}\ge1$, and $\max\{1,\log L,\log(1/h)\}\le\log(2L/h)$.

\medskip
\noindent{\bf Step 5: construction of the vectors $z_\ell$.}
Let $x$ satisfy \eqref{eq-x-cond} and let
${\bf X}=(x)_{a=Q}^{2Q-1}$. Then $\|{\bf X}\|_Q=\|x\|_2\le1$.
By \eqref{eq:matrix-measurement},
\begin{equation}\label{eq:matrix-average-est}
|\langle{\bf W}_j,{\bf X}\rangle_Q-\langle{\bf v}_j,x\rangle|
\le\frac1Q\sum_{a=Q}^{2Q-1}
|\langle{\bf u}_{ja}^\pi-{\bf v}_j,x\rangle|
\le h.
\end{equation}
Suppose $\|{\bf X}-{\bf Y}\|_Q\le1$ and
$|\langle{\bf W}_j,{\bf X}-{\bf Y}\rangle_Q|>(r+1)h$. Then, by \eqref{eq-W-est}, we have
\begin{align*}
(r+1)h
<|\langle{\bf W}_j,{\bf X}-{\bf Y}\rangle_Q|
&\le\sum_{\ell=1}^r
|\langle{\bf U}_{j\ell},{\bf X}-{\bf Y}\rangle_Q|
+\biggl\|{\bf W}_j-\sum_{\ell=1}^r{\bf U}_{j\ell}\biggr\|_Q
\|{\bf X}-{\bf Y}\|_Q\\
&\le\sum_{\ell=1}^r
|\langle{\bf U}_{j\ell},{\bf X}-{\bf Y}\rangle_Q|+h.
\end{align*}
Hence, for some $\ell\in\{1,\ldots,r\}$,
\[
|\langle{\bf U}_{j\ell},{\bf X}-{\bf Y}\rangle_Q|>h.
\]
For $\sigma=\operatorname{sgn}\langle{\bf U}_{j\ell},
{\bf X}-{\bf Y}\rangle_Q$, we have
\begin{align}\label{eq:matrix-update}
\|{\bf X}-{\bf Y}\|_Q^2
-\biggl\|{\bf X}-{\bf Y}
-\sigma\frac{hQ}{d_{\ell-1}}{\bf U}_{j\ell}\biggr\|_Q^2
&=2\frac{hQ}{d_{\ell-1}}
|\langle{\bf U}_{j\ell},{\bf X}-{\bf Y}\rangle_Q|
-\biggl(\frac{hQ}{d_{\ell-1}}\biggr)^2\|{\bf U}_{j\ell}\|_Q^2\\
&\ge2\frac{h^2Q}{d_{\ell-1}}-\frac{h^2Q}{d_{\ell-1}}
=\frac{h^2Q}{d_{\ell-1}}\ge h^2,
\nonumber
\end{align}
where we used $\|{\bf U}_{j1}\|_Q^2\le\frac{d_0}{Q}$ for $\ell=1$
and \eqref{eq:matrix-U-norm} for $2\le\ell\le r$.

Let $({\bf Y}^{(0)},j_0)=(0,\pi^{-1}(1))$. If
$|\langle{\bf W}_{j_t},{\bf X}-{\bf Y}^{(t)}\rangle_Q|>(r+1)h$,
then let
\[
\ell_t=\min\bigl\{\ell\in\{1,\ldots,r\}\colon
|\langle{\bf U}_{j_t\ell},{\bf X}-{\bf Y}^{(t)}\rangle_Q|>h\bigr\},
\quad
\sigma_t=\operatorname{sgn}
\langle{\bf U}_{j_t\ell_t},{\bf X}-{\bf Y}^{(t)}\rangle_Q,
\]
and
\[
({\bf Y}^{(t+1)},j_{t+1})
=
\biggl(
{\bf Y}^{(t)}+\frac{\sigma_t hQ}{d_{\ell_t-1}}{\bf U}_{j_t\ell_t},
j_t
\biggr).
\]
If $|\langle{\bf W}_{j_t},{\bf X}-{\bf Y}^{(t)}\rangle_Q|\le(r+1)h$
and $\pi(j_t)<m$, then let $\ell_t=0$ and
\[
({\bf Y}^{(t+1)},j_{t+1})
=
\bigl({\bf Y}^{(t)},\pi^{-1}(\pi(j_t)+1)\bigr).
\]
If $|\langle{\bf W}_{j_t},{\bf X}-{\bf Y}^{(t)}\rangle_Q|\le(r+1)h$
and $\pi(j_t)=m$, the sequence ends at $T=t$.

Since $\|{\bf X}-{\bf Y}^{(0)}\|_Q\le1$,
\eqref{eq:matrix-update} gives $\|{\bf X}-{\bf Y}^{(t)}\|_Q\le1$
at every step by induction. Hence $\ell_t$ is well defined whenever
$t<T$. There are at most $h^{-2}$ additions, each decreasing
$\|{\bf X}-{\bf Y}^{(t)}\|_Q^2$ by at least $h^2$, and at most
$m-1$ changes of $j_t$. Therefore $T<\infty$. For $1\le\ell\le r$, let
\[
n_\ell=|\{t\colon 0\le t<T,\ \ell_t=\ell\}|.
\]
Then, by \eqref{eq:matrix-update},
\begin{equation}\label{eq:matrix-additions}
\sum_{\ell=1}^r n_\ell\frac{h^2Q}{d_{\ell-1}}
\le\|{\bf X}\|_Q^2-\|{\bf X}-{\bf Y}^{(T)}\|_Q^2
\le\|{\bf X}\|_Q^2\le1.
\end{equation}

For $1\le\ell\le r$ and $1\le j\le m$, let
\[
z_\ell(j):=
\sum_{\substack{0\le t<T\\ j_t=j,\ \ell_t=\ell}}\sigma_t.
\]
Then $z_\ell\in\mathbb Z^m$ and $\|z_\ell\|_1\le n_\ell$.
By \eqref{eq:matrix-additions} and since $d_{\ell-1}\le Q$, we have
\[
\sum_{\ell=1}^r\|z_\ell\|_1
\le\sum_{\ell=1}^r n_\ell\le h^{-2}.
\]

Since $\pi(j_0)=1$, $\pi(j_T)=m$ and
$\pi(j_{t+1})-\pi(j_t)\in\{0,1\}$ for $0\le t<T$,
every $k\in\{1,\ldots,m\}$ occurs among $j_0,\ldots,j_T$. For
$1\le k\le m$, let
\[
T_k=\max\{t\colon 0\le t\le T,\ j_t=k\}.
\]
Either $T_k=T$ or $j_{T_k+1}\ne k$. In both cases,
\[
|\langle{\bf W}_k,{\bf X}-{\bf Y}^{(T_k)}\rangle_Q|
\le(r+1)h.
\]
For $0\le t<T$ with $\ell_t\ge1$, we have $t<T_k$ if and only if
$\pi(j_t)\le\pi(k)$. Hence,
\begin{equation}\label{eq:matrix-Y-equality}
{\bf Y}^{(T_k)}
=
\sum_{\substack{0\le t<T_k\\ \ell_t\ge1}}
\frac{\sigma_t hQ}{d_{\ell_t-1}}{\bf U}_{j_t\ell_t}
=
\sum_{\ell=1}^r\frac{hQ}{d_{\ell-1}}
\sum_{j\colon \pi(j)\le\pi(k)}z_\ell(j){\bf U}_{j\ell}.
\end{equation}
By \eqref{eq:matrix-average-est},
\begin{align}\label{eq:matrix-1-est}
|\langle{\bf v}_k,x\rangle-\langle{\bf W}_k,{\bf Y}^{(T_k)}\rangle_Q|
&\le |\langle{\bf v}_k,x\rangle-\langle{\bf W}_k,{\bf X}\rangle_Q|
+|\langle{\bf W}_k,{\bf X}-{\bf Y}^{(T_k)}\rangle_Q|\\
&\le h+(r+1)h=(r+2)h.
\nonumber
\end{align}

For each $1\le k\le m$, \eqref{eq:matrix-Y-equality}
and the definition of $(M_\ell)_{kj}$ give
\[
\langle{\bf W}_k,{\bf Y}^{(T_k)}\rangle_Q
-\sum_{\ell=1}^r(M_\ell z_\ell)_k
=
\sum_{\ell=1}^r\frac{hQ}{d_{\ell-1}}
\sum_{\substack{\pi(j)\le\pi(k)\\ (j,k)\notin A_{\tau_{d_\ell}}}}
z_\ell(j)\langle{\bf W}_k,{\bf U}_{j\ell}\rangle_Q.
\]
From $\|z_\ell\|_1\le n_\ell$, \eqref{eq:matrix-inner-prod-est},
and \eqref{eq:matrix-additions}, we obtain
\[
\biggl|\langle{\bf W}_k,{\bf Y}^{(T_k)}\rangle_Q
-\sum_{\ell=1}^r(M_\ell z_\ell)_k\biggr|
\le\frac{h^2}{2}\sum_{\ell=1}^r\frac{hQ}{d_{\ell-1}}\|z_\ell\|_1
\le\frac h2\sum_{\ell=1}^r n_\ell\frac{h^2Q}{d_{\ell-1}}
\le\frac h2.
\]
Combining this estimate with \eqref{eq:matrix-1-est} gives
\[
\max_{1\le k\le m}
\biggl|\langle{\bf v}_k,x\rangle-\sum_{\ell=1}^r(M_\ell z_\ell)_k\biggr|
\le(r+2)h+\frac h2\le(r+3)h.
\]

By \eqref{eq:matrix-sparsity}, $\|z_\ell\|_1\le n_\ell$,
and $\frac{d_{\ell-1}}{d_\ell}=\lceil h^{-2/r}\rceil$, we obtain
\begin{align*}
\sum_{\ell=1}^r\|z_\ell\|_1\log(2+s(M_\ell))
&\le C(p,r)\log(2L/h)\sum_{\ell=1}^r n_\ell\frac{Q}{d_\ell}\\
&=C(p,r)\log(2L/h)\bigl\lceil h^{-2/r}\bigr\rceil
\sum_{\ell=1}^r n_\ell\frac{Q}{d_{\ell-1}}
\le2C(p,r)h^{-2-2/r}\log(2L/h),
\end{align*}
where the last inequality follows from \eqref{eq:matrix-additions}
and $\lceil h^{-2/r}\rceil\le2h^{-2/r}$.
\end{proof}

\subsection{Deduction of Lemma \ref{lemma-decomp-1} from Lemma \ref{lemma-key}}

We split the deduction into several lemmas.

\begin{lemma}\label{lemma-decomp-truncation}
Let $p>2$, $L\ge2$, $h\in(0, 1/8)$, and let $m,N,r\in\mathbb N$
with $r\ge2$. Let vectors ${\bf v}_1,\ldots,{\bf v}_m,x\in\mathbb R^N$
satisfy
\[
\sum_{j=1}^m|\langle{\bf v}_j,x\rangle|^p\le L.
\]
Let $M_1,\ldots,M_r$ be real $m\times m$ matrices with
$s(M_1)\le\ldots\le s(M_r)$, and let $z_1,\ldots,z_r\in\mathbb Z^m$
satisfy
\[
\max_{1\le j\le m}
\biggl|\langle{\bf v}_j,x\rangle-\sum_{d=1}^r(M_d z_d)_j\biggr|
\le (r+3)h,
\quad
\sum_{d=1}^r\|z_d\|_1\le h^{-2}.
\]
For $1\le\ell\le r$, let
\[
\theta_\ell=2^{r-\ell}(r+4)h,
\quad
S_\ell=Lh^{-p}+h^{-2}s(M_\ell).
 \]
Let $y_{r+1}=0\in\mathbb R^m$ and, for $\ell=r,\ldots,1$, let
\[
y_\ell(j)=
y_{\ell+1}(j)\mathbf{1}_{\{|y_{\ell+1}(j)|>\theta_\ell\}}
+(M_\ell z_\ell)_j
\quad \forall j\in\{1,\ldots,m\}.
\]
Then
\[
\max_{1\le j\le m}|y_1(j)-\langle{\bf v}_j,x\rangle|
\le 2^r(r+4)h
\]
and
\begin{equation}\label{eq:decomp-support}
\bigl|\{j\in\{1,\ldots,m\}\colon |y_{\ell+1}(j)|>\theta_\ell\}\bigr|
\le S_\ell
\quad \forall \ell\in\{1,\ldots,r\}.
\end{equation}
\end{lemma}

\begin{proof}
For $1\le d\le r$, the recursion gives
\[
y_d(j)-y_{d+1}(j)-(M_d z_d)_j
=-y_{d+1}(j)\mathbf{1}_{\{|y_{d+1}(j)|\le\theta_d\}}
\quad \forall j\in\{1,\ldots,m\}.
\]
For $0\le\ell\le r$, summing over $d=\ell+1,\ldots,r$ and using
$y_{r+1}=0$ gives
\[
y_{\ell+1}(j)-\sum_{d=\ell+1}^r(M_d z_d)_j
=-\sum_{d=\ell+1}^r
y_{d+1}(j)\mathbf{1}_{\{|y_{d+1}(j)|\le\theta_d\}}.
\]
Hence
\[
\biggl|y_{\ell+1}(j)-\sum_{d=\ell+1}^r(M_d z_d)_j\biggr|
\le\sum_{d=\ell+1}^r\theta_d.
\]
If $(M_d z_d)_j=0$ for $1\le d\le\ell$, the sum inside the absolute
value equals $\sum_{d=1}^r(M_d z_d)_j$. The approximation hypothesis
then gives
\[
|y_{\ell+1}(j)-\langle{\bf v}_j,x\rangle|
\le\sum_{d=\ell+1}^r\theta_d+(r+3)h.
\]
For $\ell=0$, this holds for every $j$, and
\[
\sum_{d=1}^r\theta_d+(r+3)h
=(r+4)h(2^r-1)+(r+3)h
\le 2^r(r+4)h.
\]

For $1\le\ell\le r$, the definition of $\theta_\ell$ gives
\[
\theta_\ell-\sum_{d=\ell+1}^r\theta_d
=(r+4)h\biggl(2^{r-\ell}-\sum_{d=\ell+1}^r2^{r-d}\biggr)
=(r+4)h.
\]
Thus, if $|y_{\ell+1}(j)|>\theta_\ell$ and $(M_d z_d)_j=0$ for
$1\le d\le\ell$, then
\[
|\langle{\bf v}_j,x\rangle|
\ge |y_{\ell+1}(j)|-|y_{\ell+1}(j)-\langle{\bf v}_j,x\rangle|
>\theta_\ell-\sum_{d=\ell+1}^r\theta_d-(r+3)h=h.
\]
Consequently,
\[
\{j\colon |y_{\ell+1}(j)|>\theta_\ell\}
\subset
\{j\colon |\langle{\bf v}_j,x\rangle|>h\}
\cup\bigcup_{d=1}^\ell\operatorname{supp}(M_d z_d).
\]
The first set on the right has at most $Lh^{-p}$ elements, since
\[
h^p\bigl|\{j\colon |\langle{\bf v}_j,x\rangle|>h\}\bigr|
\le\sum_{j=1}^m|\langle{\bf v}_j,x\rangle|^p\le L.
\]
For the other sets, we have
\[
\operatorname{supp}(M_d z_d)
\subset \bigcup_{\nu\in\operatorname{supp}z_d}
\{j\colon (M_d)_{j\nu}\ne0\}.
\]
Each column of $M_d$ has at most $s(M_d)$ nonzero entries, and
$|\operatorname{supp}z_d|\le\|z_d\|_1$ because the coordinates of
$z_d$ are integers. Therefore,
\[
\bigl|\{j\colon |y_{\ell+1}(j)|>\theta_\ell\}\bigr|
\le Lh^{-p}+\sum_{d=1}^\ell s(M_d)\|z_d\|_1
\le Lh^{-p}+h^{-2}s(M_\ell)=S_\ell,
\]
where the last inequality uses $s(M_d)\le s(M_\ell)$ for $d\le\ell$.
\end{proof}

\begin{lemma}\label{lemma-decomp-list}
Let $m,T\in\mathbb N$, $S\ge1$, and let
$(A_1,\omega_1),\ldots,(A_n,\omega_n)$ be a finite list, possibly
empty, with $A_\gamma\in\mathbb R^m\setminus\{0\}$ and
$\omega_\gamma\in(0, 1]$. Suppose that $|\operatorname{supp}A_\gamma|\le S$
for $1\le\gamma\le n$ and
\begin{equation}\label{eq:decomp-list-weight}
\sum_{\substack{1\le\gamma\le n\\ A_\gamma(j)\ne0}}\omega_\gamma
\le\frac{1}{2TS}
\quad \forall j\in\{1,\ldots,m\}.
\end{equation}
There exist a finite set $\mathcal U\subset\mathbb R^m\setminus\{0\}$
and weights $w(U)\in(0,1]$ for $U\in\mathcal U$ such that
\[
\sum_{\substack{U\in\mathcal U\\ U(j)\ne0}}w(U)\le1
\quad \forall j\in\{1,\ldots,m\},
\]
and, 
for every $I_0\subset\{1,\ldots,n\}$ with $|I_0|\le T$, there
exists a subset $\mathcal U(I_0)\subset\mathcal U$ whose vectors
have pairwise disjoint supports and satisfy
\[
\sum_{U\in\mathcal U(I_0)}U=\sum_{\gamma\in I_0}A_\gamma,
\quad
|\mathcal U(I_0)|\le |I_0|,
\quad
\sum_{U\in\mathcal U(I_0)}\log\frac{1}{w(U)}
\le\sum_{\gamma\in I_0}\log\frac{1}{\omega_\gamma}.
\]
\end{lemma}

\begin{proof}
Let $\mathcal U$ be the set of all nonzero sums
$\sum_{\gamma\in I}A_\gamma$ over $I\subset\{1,\ldots,n\}$ with
$1\le |I|\le T$ such that
\begin{equation}\label{eq:decomp-support-intersection}
\biggl(\bigcup_{\gamma\in J}\operatorname{supp}A_\gamma\biggr)
\cap
\biggl(\bigcup_{\gamma\in I\setminus J}\operatorname{supp}A_\gamma\biggr)
\ne\varnothing\quad \forall J\subset I, \quad
J\notin\{\varnothing,I\}.
\end{equation}
For $U\in\mathcal U$, let
\[
w(U):=
\sum_{\substack{I\subset\{1,\ldots,n\}\\ 1\le |I|\le T\\
I\text{ satisfies }\eqref{eq:decomp-support-intersection}\\
\sum_{\gamma\in I}A_\gamma=U}}
\prod_{\gamma\in I}\omega_\gamma>0.
\]

For $j\in\{1,\ldots,m\}$ and $t\in\{1,\ldots, T\}$, let
$\mathcal T_t(j)$ be the set of tuples of distinct indices
$(\gamma_1,\ldots,\gamma_t)\in\{1,\ldots,n\}^t$ such that
$A_{\gamma_1}(j)\ne0$ and
\[
\operatorname{supp}A_{\gamma_q}\cap
\biggl(\bigcup_{v=1}^{q-1}\operatorname{supp}A_{\gamma_v}\biggr)
\ne\varnothing
\quad \forall q\in\{2,\ldots,t\}.
\]

For $1\le t<T$ and $(\gamma_1,\ldots,\gamma_t)\in\mathcal T_t(j)$,
by \eqref{eq:decomp-list-weight} and
by the assumption $|\operatorname{supp}A_{\gamma_q}|\le S$ for $q\in\{1,\ldots, t\}$,
we have
\begin{align*}
\sum_{\substack{1\le\gamma\le n,\ \gamma\notin\{\gamma_1,\ldots,\gamma_t\}\\
\operatorname{supp}A_\gamma\cap
\bigl(\bigcup_{q=1}^t\operatorname{supp}A_{\gamma_q}\bigr)
\ne\varnothing}}
\omega_\gamma
\le
\sum_{\nu\in\bigcup_{q=1}^t\operatorname{supp}A_{\gamma_q}}
\sum_{\substack{1\le\gamma\le n\\ A_\gamma(\nu)\ne0}}\omega_\gamma
\le tS\frac{1}{2TS}\le\frac{1}{2}.
\end{align*}
Hence
\[
\sum_{(\gamma_1,\ldots,\gamma_{t+1})\in\mathcal T_{t+1}(j)}
\prod_{q=1}^{t+1}\omega_{\gamma_q}
\le\frac{1}{2}
\sum_{(\gamma_1,\ldots,\gamma_t)\in\mathcal T_t(j)}
\prod_{q=1}^t\omega_{\gamma_q}.
\]
Inductively, by \eqref{eq:decomp-list-weight},
for $1\le t\le T$, we obtain
\[
\sum_{(\gamma_1,\ldots,\gamma_t)\in\mathcal T_t(j)}
\prod_{q=1}^t\omega_{\gamma_q}
\le 2^{-(t-1)}
\sum_{(\gamma)\in\mathcal T_1(j)}
\omega_{\gamma}
\le 
2^{-(t-1)}\frac{1}{2TS}.
\]

If $U\in \mathcal U$ and $U(j)\ne 0$,
then, for every set
$I$ satisfying \eqref{eq:decomp-support-intersection}
such that $U = \sum_{\gamma\in I}A_\gamma$ and $1\le |I|\le T$, its elements can be ordered
as a tuple in $\mathcal T_{|I|}(j)$. Indeed, there is an index
$\gamma_1\in I$ with $A_{\gamma_1}(j)\ne0$. At each step before all
indices have been used, \eqref{eq:decomp-support-intersection}
with $J=\{\gamma_1,\ldots,\gamma_t\}$ gives an index in $I\setminus J$
whose support intersects the union of the supports for the indices in $J$.
It is clear that 
distinct sets give distinct tuples. Hence
\[
\sum_{\substack{U\in\mathcal U\\ U(j)\ne0}}w(U)
\le \sum_{t=1}^T
\sum_{(\gamma_1,\ldots,\gamma_t)\in\mathcal T_t(j)}
\prod_{q=1}^t\omega_{\gamma_q}
\le \frac{1}{2TS}\sum_{t=1}^\infty2^{-(t-1)}
=\frac{1}{TS}\le1.
\]
Since each $U\in\mathcal U$ has a nonzero coordinate, this also
gives $w(U)\le1$.

It remains to represent the sums $\sum_{\gamma\in I_0}A_\gamma$. For $I_0=\varnothing$,
let $\mathcal U(I_0)=\varnothing$. Suppose $I_0\ne\varnothing$.
Consider the partitions of $I_0$ in which any two distinct parts $I,I'$
satisfy
\begin{equation}\label{eq-part-cond}
\biggl(\bigcup_{\gamma\in I}\operatorname{supp}A_\gamma\biggr)
\cap
\biggl(\bigcup_{\gamma\in I'}\operatorname{supp}A_\gamma\biggr)
=\varnothing.
\end{equation}
The partition with one part satisfies this condition. Among these
partitions, let $\mathcal P$ have the largest number of parts.
Every part $I\in\mathcal P$ satisfies
\eqref{eq:decomp-support-intersection}. Indeed, otherwise, some nonempty
proper subset $J\subset I$ would satisfy
\[
\biggl(\bigcup_{\gamma\in J}\operatorname{supp}A_\gamma\biggr)
\cap
\biggl(\bigcup_{\gamma\in I\setminus J}\operatorname{supp}A_\gamma\biggr)
=\varnothing.
\]
Replacing $I$ in the partition $\mathcal{P}$ by $J$ and $I\setminus J$ gives
a partition that satisfies \eqref{eq-part-cond} and has one more part than $\mathcal{P}$.
This contradicts the choice of $\mathcal{P}$.

Let $\mathcal U(I_0)$ consist of the nonzero sums
$\sum_{\gamma\in I}A_\gamma$ for $I\in\mathcal P$. 
Each such sum is in $\mathcal U$, since $1\le |I|\le |I_0|\le T$
and $I$ satisfies \eqref{eq:decomp-support-intersection}.
Moreover, 
the nonzero sums have pairwise disjoint supports and are distinct.
They sum to $\sum_{\gamma\in I_0}A_\gamma$ and their number is at
most $|I_0|$.

For each nonzero sum $U=\sum_{\gamma\in I}A_\gamma$ with
$I\in\mathcal P$, its weight satisfies
\[
w(U)\ge\prod_{\gamma\in I}\omega_\gamma,
\quad
\log\frac{1}{w(U)}\le\sum_{\gamma\in I}\log\frac{1}{\omega_\gamma}.
\]
Since $\omega_\gamma\le1$, we obtain
\[
\sum_{U\in\mathcal U(I_0)}\log\frac{1}{w(U)}
\le\sum_{\gamma\in I_0}\log\frac{1}{\omega_\gamma},
\]
which concludes the proof.
\end{proof}

\begin{lemma}\label{lemma-decomp-fixed-h}
Let $p>2$, $L\ge2$, $h\in(0,1/8)$, and $m,N,r\in\mathbb N$
with $r\ge2$. Let vectors ${\bf v}_1,\ldots,{\bf v}_m\in\mathbb R^N$
satisfy $\|{\bf v}_j\|_2\le1$ for $j\in\{1, \ldots, m\}$.
There exist a finite set $\mathcal U_1\subset\mathbb R^m\setminus\{0\}$
and weights $w_1(U)\in(0,1]$ for $U\in\mathcal U_1$ such that
\[
\sum_{\substack{U\in\mathcal U_1\\ U(j)\ne0}}w_1(U)\le1
\quad \forall j\in\{1,\ldots,m\},
\]
and, for every $x\in\mathbb R^N$ satisfying
\begin{equation}\label{eq:decomp-fixed-h-x}
\|x\|_2\le1,
\quad
\sum_{j=1}^m|\langle{\bf v}_j,x\rangle|^p\le L,
\end{equation}
there exists a subset $\mathcal U_1(x)\subset\mathcal U_1$
whose vectors have pairwise disjoint supports and satisfy
\[
\max_{1\le j\le m}
\biggl|\sum_{U\in\mathcal U_1(x)}U(j)-\langle{\bf v}_j,x\rangle\biggr|
\le2^r(r+4)h,
\]
\[
|\mathcal U_1(x)|\le h^{-2},
\quad
\sum_{U\in\mathcal U_1(x)}\log\frac{1}{w_1(U)}
\le C(p,r)h^{-2-2/r}\log\frac{2L}{h}.
\]
\end{lemma}

\begin{proof}
Let $M_1,\ldots,M_r$ be the matrices from Lemma \ref{lemma-key}. Without loss of generality, we may assume that $s(M_1)\le\ldots\le s(M_r)$. Let $\theta_\ell=2^{r-\ell}(r+4)h$,
and
$S_\ell=Lh^{-p}+h^{-2}s(M_\ell)$.

Let $\mathcal U_{r+1}=\varnothing$. For $\ell=r,\ldots,1$,
suppose that $\mathcal U_{\ell+1}$ and its weights have been
constructed, with
\begin{equation}\label{eq:decomp-stage-weight}
\sum_{\substack{U\in\mathcal U_{\ell+1}\\ U(j)\ne0}}w_{\ell+1}(U)
\le1
\quad \forall j\in\{1,\ldots,m\}.
\end{equation}
At step $\ell$, we form a finite list of pairs $(A,\omega)$ with
$A\in\mathbb R^m\setminus\{0\}$ and $\omega\in(0,1]$ by the following rules.

For each nonzero column $\nu$ of $M_\ell$ and each $a\in\mathbb Z$
with $1\le |a|\le h^{-2}$, we add to the list the pair $(A,\omega)$
given by
\[
A(j)=a(M_\ell)_{j\nu}
\quad\forall j\in\{1,\ldots,m\},
\quad\text{and}\quad
\omega=\frac{h^4}{8S_\ell(2+s(M_\ell))}.
\]

For each $U\in\mathcal U_{\ell+1}$, let
\[
A(j)=U(j)\mathbf{1}_{\{|U(j)|>\theta_\ell\}}
\quad\forall j\in\{1,\ldots,m\}.
\]
If $1\le|\operatorname{supp}A|\le S_\ell$, we add to the list the pair
$(A,\omega)$ with
\[
\omega=\frac{h^2}{8S_\ell}w_{\ell+1}(U).
\]
Different choices of $(\nu,a)$ or $U$ give separate entries even
when the resulting pairs coincide. Let
$(A_1,\omega_1),\ldots,(A_{n_\ell},\omega_{n_\ell})$ be the resulting
list.

Every vector in the list has at most $S_\ell$ nonzero coordinates.
At a fixed coordinate $j$,
at most $s(M_\ell)$ columns have a nonzero entry and there are at most
$2h^{-2}$ choices of $a$. A vector obtained from $U\in\mathcal U_{\ell+1}$ can be nonzero
at $j$ only if $U(j)\ne0$. Thus \eqref{eq:decomp-stage-weight} gives
\[
\sum_{\substack{1\le\gamma\le n_\ell\\ A_\gamma(j)\ne0}}\omega_\gamma
\le
2h^{-2}s(M_\ell)\frac{h^4}{8S_\ell(2+s(M_\ell))}
+\frac{h^2}{8S_\ell}
\sum_{\substack{U\in\mathcal U_{\ell+1}\\ U(j)\ne0}}w_{\ell+1}(U)
\le\frac{h^2}{4S_\ell}+\frac{h^2}{8S_\ell}
\le\frac{h^2}{2S_\ell}.
\]
Since $S_\ell\ge1$ and
$\frac{h^2}{2S_\ell}\le\frac{1}{2\lfloor h^{-2}\rfloor S_\ell}$,
Lemma \ref{lemma-decomp-list} applies with $T=\lfloor h^{-2}\rfloor$
and $S=S_\ell$. It gives the corresponding family $\mathcal U_\ell$ and weights
$w_\ell$ satisfying
\[
\sum_{\substack{U\in\mathcal U_\ell\\ U(j)\ne0}}w_\ell(U)\le1
\quad \forall j\in\{1,\ldots,m\}.
\]

Fix $x$ satisfying \eqref{eq:decomp-fixed-h-x}. Let $z_1,\ldots,z_r$
be the coefficient vectors from Lemma \ref{lemma-key}, numbered to
correspond to $M_1,\ldots,M_r$, and let $y_1,\ldots,y_{r+1}$ be as
in Lemma \ref{lemma-decomp-truncation}. 
We now construct subsets $\mathcal U_\ell(x)\subset\mathcal U_\ell$
such that the vectors in each $\mathcal U_\ell(x)$ have pairwise
disjoint supports,
\[
y_\ell=\sum_{U\in\mathcal U_\ell(x)}U,
\quad\text{and}\quad
|\mathcal U_\ell(x)|\le\sum_{d=\ell}^r\|z_d\|_1.
\]
For $\ell=r+1$, these assertions hold with
$\mathcal U_{r+1}(x)=\varnothing$. Suppose that
$\mathcal U_{\ell+1}(x)$ has been constructed.

Let $I_0$ contain the indices in the list at step $\ell$ obtained
from the following choices. For each $U\in\mathcal U_{\ell+1}(x)$,
we include in $I_0$ the index corresponding to
\[
A(j)=U(j)\mathbf{1}_{\{|U(j)|>\theta_\ell\}}
\quad \forall j\in\{1,\ldots,m\},
\]
if $A\ne0$. If $A(j)\ne0$, disjointness of the supports gives
$y_{\ell+1}(j)=U(j)$, so $|y_{\ell+1}(j)|>\theta_\ell$.
By \eqref{eq:decomp-support}, we have
$|\operatorname{supp}A|\le S_\ell$, so this entry belongs to the list.
For each nonzero column $\nu$ with $z_\ell(\nu)\ne0$, we include
in $I_0$ the index corresponding to $(\nu,z_\ell(\nu))$. This entry belongs to
the list because $z_\ell(\nu)$ is an integer with
$1\le |z_\ell(\nu)|\le\|z_\ell\|_1\le h^{-2}$.

For each $j\in\{1,\ldots,m\}$, disjointness of the supports gives
\[
\sum_{\gamma\in I_0}A_\gamma(j)
=
\sum_{U\in\mathcal U_{\ell+1}(x)}
U(j)\mathbf{1}_{\{|U(j)|>\theta_\ell\}}
+\sum_{\nu=1}^m z_\ell(\nu)(M_\ell)_{j\nu}
=y_{\ell+1}(j)\mathbf{1}_{\{|y_{\ell+1}(j)|>\theta_\ell\}}
+(M_\ell z_\ell)_j=y_\ell(j).
\]
Moreover,
\[
|I_0|\le|\mathcal U_{\ell+1}(x)|+
|\operatorname{supp}(z_\ell)|
\le 
|\mathcal U_{\ell+1}(x)|+\|z_\ell\|_1
\le\sum_{d=\ell}^r\|z_d\|_1\le h^{-2}.
\]
In particular, $|I_0|\le\lfloor h^{-2}\rfloor$. 
Let $\mathcal U_\ell(x)$ be the set provided by
Lemma \ref{lemma-decomp-list} corresponding to the index set $I_0$. Then $|\mathcal U_\ell(x)|\le |I_0|$, the vectors from 
$\mathcal U_\ell(x)$ have pairwise
disjoint supports, and 
\[
\sum_{U\in\mathcal U_\ell(x)}U=\sum_{\gamma\in I_0}A_\gamma
=y_\ell.
\]
Moreover,
\[
\sum_{U\in\mathcal U_\ell(x)}\log\frac{1}{w_\ell(U)}
\le\sum_{\gamma\in I_0}\log\frac{1}{\omega_\gamma}.
\]
If $\gamma\in I_0$ corresponds to a column of $M_\ell$, then
\[
\log\frac{1}{\omega_\gamma}
=\log(8S_\ell h^{-4})+\log(2+s(M_\ell)).
\]
If $\gamma\in I_0$ corresponds to $U\in\mathcal U_{\ell+1}(x)$,
then, since $h<1$,
\[
\log\frac{1}{\omega_\gamma}
=\log(8S_\ell h^{-2})+\log\frac{1}{w_{\ell+1}(U)}
\le\log(8S_\ell h^{-4})+\log\frac{1}{w_{\ell+1}(U)}.
\]
Since there are at most $\|z_\ell\|_1$ entries from columns and
at most one entry from each $U\in\mathcal U_{\ell+1}(x)$, we obtain
\[
\sum_{U\in\mathcal U_\ell(x)}\log\frac{1}{w_\ell(U)}
\le
\sum_{U\in\mathcal U_{\ell+1}(x)}\log\frac{1}{w_{\ell+1}(U)}
+\log(8S_\ell h^{-4})\sum_{d=\ell}^r\|z_d\|_1
+\|z_\ell\|_1\log(2+s(M_\ell)).
\]
Summing over $\ell=1,\ldots,r$ and using
$\mathcal U_{r+1}(x)=\varnothing$ gives
\[
\sum_{U\in\mathcal U_1(x)}\log\frac{1}{w_1(U)}
\le
\sum_{d=1}^r\|z_d\|_1
\biggl(\log(2+s(M_d))+\sum_{\ell=1}^d\log(8S_\ell h^{-4})\biggr).
\]
For $1\le\ell\le d\le r$, the inequalities
$s(M_\ell)\le s(M_d)$ and $h^{-2}\le Lh^{-p}$ give
\[
S_\ell\le Lh^{-p}(2+s(M_d)).
\]
Since $8L\le(2L)^{p+4}$, it follows that
\[
\log(8S_\ell h^{-4})
\le \log(8Lh^{-p-4})+\log(2+s(M_d))
\le (p+4)\log\frac{2L}{h}+\log(2+s(M_d)).
\]
By Lemma \ref{lemma-key}, we now have
\begin{align*}
\sum_{U\in\mathcal U_1(x)}\log\frac{1}{w_1(U)}
&\le r(p+4)\log\frac{2L}{h}\sum_{d=1}^r\|z_d\|_1
+(r+1)\sum_{d=1}^r\|z_d\|_1\log(2+s(M_d))\\
&\le C(p,r)h^{-2-2/r}\log\frac{2L}{h}.
\end{align*}
Finally, $|\mathcal U_1(x)|\le\sum_{d=1}^r\|z_d\|_1\le h^{-2}$,
and the approximation estimate follows from Lemma
\ref{lemma-decomp-truncation},
since $y_1=\sum_{U\in\mathcal U_1(x)}U$.
\end{proof}

We are now in a position to prove Lemma \ref{lemma-decomp-1}.

\begin{proof}[Proof of Lemma \ref{lemma-decomp-1}]
For each $k\in\mathbb N$, let $\mathcal U_1(k)$ be a set from
Lemma \ref{lemma-decomp-fixed-h} corresponding to
\[
h_k=\frac{ub_k}{2^{r+2}(r+4)}\le \frac{ub_k}{16}<\frac{1}{8}
\]
and let $w_{1,k}(U)$ be the weight of $U\in\mathcal U_1(k)$.

Let $\mathcal V$ consist of all nonzero vectors
\[
V=\bigl(b_k^{-p}\phi_{b_k,p}(U(j))\bigr)_{j=1}^m,\quad U\in\mathcal U_1(k), \quad k\in\mathbb N.
\]
Each
$\mathcal U_1(k)$ is finite, so $\mathcal V$ is at most countable.
For $V\in\mathcal V$, let
\[
w(V)=\sum_{k=1}^\infty b_k
\sum_{\substack{U\in\mathcal U_1(k)\\
V=(b_k^{-p}\phi_{b_k,p}(U(j)))_{j=1}^m}}
w_{1,k}(U).
\]
Since $\phi_{b_k,p}(0)=0$, for each $j\in\{1,\ldots,m\}$ we have
\[
\sum_{\substack{V\in\mathcal V\\ V(j)\ne0}}w(V)
=\sum_{k=1}^\infty b_k
\sum_{\substack{U\in\mathcal U_1(k)\\
\phi_{b_k,p}(U(j))\ne0}}w_{1,k}(U)
\le\sum_{k=1}^\infty b_k
\sum_{\substack{U\in\mathcal U_1(k)\\ U(j)\ne0}}w_{1,k}(U)
\le\sum_{k=1}^\infty b_k=1.
\]
Every $V\in\mathcal V$ comes from at least one $U$ with positive
weight, so $w(V)>0$. Taking $j\in\operatorname{supp}V$ in the
preceding bound gives $w(V)\le1$.

For $k\in\mathbb N$ and $x$ satisfying
\[
\|x\|_2\le1,
\quad
\sum_{j=1}^m|\langle{\bf v}_j,x\rangle|^p\le L,
\]
let $\mathcal U_1(x,k)\subset\mathcal U_1(k)$ be the subset from
Lemma \ref{lemma-decomp-fixed-h}, and let
$s_k=\sum_{U\in\mathcal U_1(x,k)}U$. By that lemma,
\[
\max_{1\le j\le m}|s_k(j)-\langle{\bf v}_j,x\rangle|
\le2^r(r+4)h_k\le\frac{ub_k}{4}.
\]
Let $\mathcal V(x,k)$ consist of the nonzero vectors
\[
V=\bigl(b_k^{-p}\phi_{b_k,p}(U(j))\bigr)_{j=1}^m
\quad\text{for }U\in\mathcal U_1(x,k).
\]
Since $\phi_{b_k,p}(0)=0$, $\operatorname{supp} V\subset \operatorname{supp}U$ and therefore the vectors in $\mathcal V(x,k)$
have pairwise disjoint supports. At each coordinate $j$, at most
one $U\in\mathcal U_1(x,k)$ is nonzero, so
\[
b_k^{-p}\phi_{b_k,p}(s_k(j))
=\sum_{U\in\mathcal U_1(x,k)}b_k^{-p}\phi_{b_k,p}(U(j))
=\sum_{V\in\mathcal V(x,k)}V(j).
\]
Also,
\[
|\mathcal V(x,k)|\le|\mathcal U_1(x,k)|\le h_k^{-2}
\le C(r)(ub_k)^{-2}.
\]

For each $V\in\mathcal V(x,k)$, the definition of $w(V)$ gives
$w(V)\ge b_k w_{1,k}(U)$, where $U$ is the vector in
$\mathcal U_1(x,k)$ giving $V$. Since $w_{1,k}(U)\le1$, we obtain
\begin{align*}
\sum_{V\in\mathcal V(x,k)}\log\frac{1}{w(V)}
&\le
\sum_{U\in\mathcal U_1(x,k)}\log\frac{1}{w_{1,k}(U)}
+|\mathcal V(x,k)|\log\frac{1}{b_k}\\
&\le C(p,r)h_k^{-2-2/r}\log\frac{2L}{h_k}
+h_k^{-2}\log\frac{1}{b_k}
\le C(p,r)h_k^{-2-2/r}\log\frac{2L}{h_k},
\end{align*}
where the last inequality uses $h_k\le b_k$ and $h_k<1$.
Since $\frac{ub_k}{h_k}=2^{r+2}(r+4)$ depends only on $r$ and
$\log\frac{2L}{ub_k}\ge1$, this gives
\[
\sum_{V\in\mathcal V(x,k)}\log\frac{1}{w(V)}
\le C(p,r)(ub_k)^{-2-2/r}\log\frac{2L}{ub_k}.
\]
This completes the proof of Lemma \ref{lemma-decomp-1}.
\end{proof}

\section*{Use of AI Tools}

The authors acknowledge the use of ChatGPT~6.2~Astra to develop the main mathematical argument and of ChatGPT~6.2~Sol for language and stylistic editing of the manuscript. All AI-generated material used was reviewed and revised by the authors. The authors take full responsibility for the content of the paper.

\end{document}